\documentclass[oneside,english]{amsart}
\usepackage[T1]{fontenc}
\usepackage[utf8]{inputenc}
\usepackage{enumitem}
\usepackage{amstext}
\usepackage{amsthm}
\usepackage{amssymb}

\makeatletter

\usepackage{amsthm}
\allowdisplaybreaks[2]
\newcommand{\qbinom}[2]{\genfrac{[}{]}{0pt}{}{#1}{#2}_{q}}
\newcommand{\ev}{\mathcal E}
\newcommand{\ua}{\mathcal A}
\newcommand{\ub}{\mathcal B}

\DeclareMathOperator{\sech}{sech}

\title[Umbral expressions for Hankel determinants]{Umbral Symbolic Expressions and Proofs\\for Hankel Determinants}

\author[K. Chen]{Kehan Chen}
\address{Class of 2029, Duke Kunshan University, Kunshan, Suzhou, Jiangsu Province, 215316, PR China}
\email[K. Chen]{kehan.chen@dukekunshan.edu.cn}

\author[L. Jiu]{Lin Jiu}
\address{Zu Chongzhi Center, Duke Kunshan University, Kunshan, Suzhou, Jiangsu Province, 215316, PR China}
\email[L. Jiu]{lin.jiu@dukekunshan.edu.cn, lin.jiu.work@gmail.com}

\author[W. Zhao]{Wangwei Zhao}
\address{Class of 2028, Duke Kunshan University, Kunshan, Suzhou, Jiangsu Province, 215316, PR China}
\email[W. Zhao]{wangwei.zhao@dukekunshan.edu.cn}



\makeatother

\providecommand\theoremname{Theorem}
\theoremstyle{plain}
\newtheorem{thm}{\protect\theoremname}
\providecommand\remarkname{Remark}
\theoremstyle{remark}
\newtheorem{rem}[thm]{\protect\remarkname}
\providecommand\lemmaname{Lemma}
\theoremstyle{plain}
\newtheorem{lem}[thm]{\protect\lemmaname}
\providecommand\corollaryname{Corollary}
\newtheorem{cor}[thm]{\protect\corollaryname}
\providecommand\examplename{Example}
\theoremstyle{definition}
\newtheorem{example}[thm]{\protect\examplename}
\providecommand\propositionname{Proposition}
\theoremstyle{plain}
\newtheorem{prop}[thm]{\protect\propositionname}
\usepackage{babel}
\begin{document}
\title{A Symbolic Approach to Two Half-Degree Phenomena in Hankel Determinants}
\begin{abstract}
We use two symbolic expressions for Hankel determinants to explain
half-degree phenomena observed in earlier work on even-indexed Bernoulli
polynomials and on one of two $q$-binomial transforms. The Vandermonde
factors in these expressions directly show the degree in $x$, which
is half of the degree in each summand of the Leibniz expansion. We
also recall a symbolic proof of invariance under the ordinary binomial
transform, from one of these expressions. 
\end{abstract}

\maketitle

\section{Introduction}\label{sec:intro}

Given a sequence $\mathbf{a}=(a_{k})_{k\geq0}$, the Hankel determinant
is the determinant of the Hankel matrix, defined by
\[
H_{n}(\mathbf{a})=H_{n}(a_{k}):=\det_{0\leq i,j\leq n}(a_{i+j})=\det\begin{pmatrix}a_{0} & a_{1} & \cdots & a_{n}\\
a_{1} & a_{2} & \cdots & a_{n+1}\\
\vdots & \vdots & \ddots & \vdots\\
a_{n} & a_{n+1} & \cdots & a_{2n}
\end{pmatrix}.
\]
The calculation of $H_{n}(a_{k})$ generally relies on the connections
to the orthogonal polynomials and continued fractions; and the choices
of the sequence $\mathbf{a}$ vary from important number-theoretic
ones to those with practical applications. For instance, the problem
in \cite{JiuLi} originates from nonparametric regression in statistics.
Among the general results, such as linear combinations of left shifts
\cite{MuWangYeh} and recurrences of the right shifts \cite{RightShifts},
the classical invariance under the binomial transform is of particular
importance, recalled as follows. 
\begin{thm}
\label{thm:InvariantBinomial}For a sequence $\mathbf{a}=(a_{k})_{k\geq0}$,
define the polynomial sequence $\left(a_{k}(x)\right)_{k\geq0}$ by
\begin{equation}
a_{k}(x):=\sum^{k}_{j=0}\binom{k}{j}a_{j}x^{k-j}.\label{eq:BinomialTransformak}
\end{equation}
Then, 
\[
H_{n}(a_{k}(x))=H_{n}(a_{k}).
\]
Thus the determinant is independent of $x$. 
\end{thm}

One could prove Thm.~\ref{thm:InvariantBinomial} either by directly
manipulating the determinant \cite[Entry 445, p.~419]{Muir}, or via
the corresponding orthogonal polynomials \cite[Eq.~(10), p.~393]{JiuShi},
when $a_{k}$ is understood as the $k$th moment of a certain random
variable. Later in Subsection \ref{subsec:umbral}, we give a third
proof, following the umbral argument of Zeilberger \cite{Zeilberger}
with a common shift $x$.

This paper concerns a question about the degree of a Hankel determinant
whose entries are polynomials in $x$. Chern et. al \cite[Rems.~1.3 and 1.6]{AAM}
observed two instances in which the determinant has only half the
degree suggested by its individual summands. We study these cancellations
for the even-indexed Bernoulli polynomials and for a \emph{$q$-binomial
transform} via the \emph{$q$-binomial coefficient} $\qbinom{n}{k}$.
We will recall its definition, together with the finite $q$-binomial
theorem, in Subsection~\ref{subsec:q-prelim}. The following results
on the degrees and the leading coefficients were obtained as Thms.~1.4
and 1.5 in \cite{AAM}.
\begin{thm}
\label{thm:qKnown}Given a sequence $\left(a_{k}\right)_{k\geq0}$
, we consider two polynomial sequences via $q$-binomial transforms
\begin{equation}
a_{k}(x;q):=\sum^{k}_{\ell=0}\qbinom{k}{\ell}q^{\binom{\ell}{2}}a_{k-\ell}x^{\ell}\quad\text{and}\quad\tilde{a}_{k}(x;q):=\sum^{k}_{\ell=0}\qbinom{k}{\ell}q^{\binom{\ell}{2}}a_{\ell}x^{k-\ell}.\label{eq:QTransforms}
\end{equation}
\begin{enumerate}
\item $H_{n}(a_{k}(x;q))$ is a polynomial in $x$ of degree at most $n(n+1)$
with coefficient of $x^{n(n+1)}$ given by 
\[
a^{n+1}_{0}(-1)^{\binom{n+1}{2}}q^{3\binom{n+1}{3}}\prod^{n}_{j=1}\left(1-q^{j}\right)^{n+1-j}.
\]
\item $H_{n}(\tilde{a}_{k}(x;q))$ is a polynomial in $x$ of degree at
most $n(n+1)/2$ with coefficient of $x^{n(n+1)/2}$ given by 
\[
\left(\prod^{n}_{\ell=0}a_{\ell}\right)(-1)^{\binom{n+1}{2}}q^{2\binom{n+1}{3}}\prod^{n}_{j=1}\left(1-q^{j}\right)^{n+1-j}.
\]
\end{enumerate}
Each degree attains its stated bound when the corresponding displayed
coefficient is nonzero.
\end{thm}

When both displayed coefficients are nonzero, the degree of $H_{n}(\widetilde{a}_{k}(x;q))$
is half that of $H_{n}(a_{k}(x;q))$. It is also half the degree of
each product in its own Leibniz expansion. For the Bernoulli determinant
$H_{n}(B_{2k}((1+x)/2))$, every such product has degree $2n(n+1)$,
while the determinant has degree $n(n+1)$.

Our starting point is an umbral symbolic expression used by Zeilberger
\cite{Zeilberger} and by Krattenthaler in the proof of Heine’s formula
\cite[Sect.~6, Lem.~8]{KrattenthalerII}. For a sequence $(a_{k})_{k\geq0}$,
let $\ua_{0},\ldots,\ua_{n}$ be \emph{independent} umbral symbols
\textsl{associated} with this sequence. In our notation the expression
is
\begin{equation}
H_{n}(a_{k})=\ev_{a}\left[\left(\prod^{n}_{j=0}\mathcal{\ua}^{j}_{j}\right)\left(\prod_{0\leq i<j\leq n}\left(\ua_{j}-\ua_{i}\right)\right)\right],\label{eq:intro-umbral}
\end{equation}
where $\ev_{a}$ denotes linear umbral evaluation associated with
the sequence $a_{k}$, such that 
\[
\ev_{a}\left[\ua^{r_{0}}_{0}\cdots\ua^{r_{n}}_{n}\right]=a_{r_{0}}\cdots a_{r_{n}}.
\]
The evaluation is applied after expanding the symbolic expression.

Averaging this expression over the permutations of the independent
symbols gives a squared Vandermonde, as in (\ref{eq:AverageHankel}).
We will recall both symbolic expressions and their short proofs, since
each expression explains one of the two half-degree phenomena studied
below. Then, we will use the squared expression for the Bernoulli
polynomials. For the $q$-binomial transform, it is useful to keep
the row factors, since the determinant that remains after taking them
out is independent of $x$.

\textbf{Outline of this paper}. In Section~\ref{sec:prelim}, we
introduce the independent umbral symbols in Subsection \ref{subsec:evaluation};
Bernoulli numbers and polynomials, and their connections to linear
functionals and random variables in Subsection \ref{subsec:bernoulli-prelim};
and finally the notation and finite $q$-binomial theorem needed for
the two $q$-transforms in Subsection~\ref{subsec:q-prelim}. The
main results are stated and proved in Section~\ref{sec:main}. Subsection~\ref{subsec:umbral}
gives the umbral symbolic expressions and the proof of binomial invariance.
The explanations of the ``half-degree'' phenomena are presented
in Subsection~\ref{subsec:bernoulli-degree} for the even-indexed
Bernoulli polynomials and Subsection~\ref{subsec:q-transforms} for
the $q$-binomial transforms. 

\section{Preliminaries}\label{sec:prelim}

\subsection{Independent umbrae and evaluation}\label{subsec:evaluation}

Let $\mathbf{a}=(a_{k})_{k\geq0}$ be a sequence and we define \emph{an
umbra $\ua$ associated with $\mathbf{a}$}, which is an umbral symbol
together with a linear evaluation satisfying 
\[
\ev_{a}[\ua^{k}]=a_{k}\text{ for }k\geq0.
\]
For copies of the umbrae $\ua_{i}$ and $\ua_{j}$, they are treated
as \emph{independent}, by means of the evaluation rule:
\[
\ev_{a}[\ua^{r}_{i}\ua^{s}_{j}]=\begin{cases}
a_{r}a_{s}, & \text{if }i\ne j,\\
a_{r+s}, & \text{if }i=j.
\end{cases}
\]
Therefore, for a fixed $n$, we call $\ua_{0},\ldots,\ua_{n}$ \emph{independent}
copies of $\ua$, when the evaluation on this entire set is given
by 
\begin{equation}
\ev_{a}\!\left[\prod^{n}_{j=0}\ua^{r_{j}}_{j}\right]=\prod^{n}_{j=0}a_{r_{j}},\text{ for }r_{0},\ldots,r_{n}\geq0.\label{eq:IndependentEvaluation}
\end{equation}
The evaluation is extended linearly to polynomials in these symbols.
In particular, powers of the same symbol are combined before evaluation,
whereas different symbols are evaluated independently: 
\begin{rem}
\label{rem:evaluation}
\begin{enumerate}
\item We usually omit the evaluation symbol $\ev_{a}$ when the sequence
is clear, i.e., using only $\ua^{k}=a_{k}$. 
\item For the constant term, $1=\ua^{0}$, the evaluation also include that
$\ua^{0}=a_{0}$. In (\ref{eq:IndependentEvaluation}), every symbol
in the fixed set is included, even when its exponent is zero. Thus,
with the full set $\ua_{0},\ldots,\ua_{n}$, we have 
\[
\ev_{a}[1]=a^{n+1}_{0}.
\]
One may also normalize the sequence $\mathbf{a}$, by defining $\bar{\mathbf{a}}:=(a_{k}/a_{0})_{k\geq0}$,
if $a_{0}\neq0$. 
\item The subscript distinguishes independent copies of the umbra, instead
of powers. In particular, $\ua_{0}$ is a copy of $\ua$, and it is
not evaluated as the scalar $a_{0}$. 
\item A probabilistic interpretation is available when the sequence has
a suitable moment representation. If a random variable $X$ has moments
$a_{k}$, then independent copies of $X$ realize (\ref{eq:IndependentEvaluation}).
If a representing measure $\rho_{a}$ on $\mathbb{R}$ is available,
one may write 
\[
a_{k}=L_{a}[t^{k}]=\int_{\mathbb{R}}t^{k}\,d\rho_{a}(t).
\]
Neither the existence of a probability measure nor positivity of the
functional is assumed in the algebraic arguments.
\end{enumerate}
\end{rem}

\subsection{The Bernoulli umbrae}\label{subsec:bernoulli-prelim}

Recall that the \emph{Bernoulli numbers $B_{k}$} and \emph{Bernoulli
polynomials $B_{k}(x)$} are defined by the generating functions 
\begin{equation}
\frac{t}{e^{t}-1}=\sum^{\infty}_{k=0}B_{k}\frac{t^{k}}{k!},\qquad\frac{te^{xt}}{e^{t}-1}=\sum^{\infty}_{k=0}B_{k}(x)\frac{t^{k}}{k!}.\label{eq:BernoulliGenerating}
\end{equation}
Moreover, we have $B_{k}(0)=B_{k}$, and the first few Bernoulli numbers
are $B_{0}=1$, $B_{1}=-1/2$, and $B_{2}=1/6$. In particular, all
odd-indexed Bernoulli numbers are zero, ($B_{2k+1}=0$, for $k\in\mathbb{N}$,)
except for $B_{1}$. It is not hard to obtain, by convolution, that
\begin{equation}
B_{k}(x)=\sum^{k}_{\ell=0}\binom{k}{\ell}B_{\ell}x^{k-\ell}.\label{eq:BernoulliBinomial}
\end{equation}
As a specific example of general umbral symbols, the \emph{Bernoulli
umbra} $\ub$ satisfies $\ev_{B}[\ub^{k}]=B_{k}$, which, by (\ref{eq:BernoulliBinomial}),
yields
\[
\ev_{B}[(\ub+x)^{k}]=B_{k}(x);
\]
or just simply $\ub^{k}=B_{k}$ and $(\ub+x)^{n}=B_{n}(x)$. In \cite{ZagierI},
the probabilistic interpretation of $\ub$ is given as follows. Let
$L_{B}$ be a random variable with density function, for $t\in\mathbb{R}$,
\[
p_{B}(t)=\frac{\pi}{2}\sech^{2}(\pi t).
\]
Then the complex-valued variable $\mathrm{i}L_{B}-1/2$, where $\mathrm{i}^{2}=-1$,
gives exactly the Bernoulli umbra $\ub$. More precisely, 
\[
B_{k}(x)=\mathbb{E}\left[\left(\ub+x\right)^{k}\right]=\frac{\pi}{2}\int_{\mathbb{R}}\left(\mathrm{i}t-\frac{1}{2}+x\right)^{k}\sech^{2}(\pi t)dt.
\]
As before, $\ub_{0},\ldots,\ub_{n}$ denote independent copies of
this symbol, and now can be understood as a sequence of i.i.d.~random
variables. Applications of such setup extends to, e.g., the Bernoulli-Barnes
polynomials in \cite{JiuMollVignatBarnes}. 

In this work, we also make use of the symmetry 
\[
B_{k}(1-x)=(-1)^{k}B_{k}(x),
\]
which follows from the generating function (\ref{eq:BernoulliGenerating})
by replacing $t$ with $-t$. In particular, for $r\geq0$, 
\[
B_{2r+1}\left(\frac{1}{2}\right)=0\quad\text{and}\quad B_{2r}\left(\frac{1+x}{2}\right)=B_{2r}\left(\frac{1-x}{2}\right).
\]
Therefore, we introduce the shifted symbol $\ub'=\ub+1/2$, satisfying
\[
\ev_{B'}[(\ub')^{k}]=B_{k}\left(\frac{1}{2}\right).
\]

\subsection{Notation of $q$-symbols and the finite $q$-binomial theorem}\label{subsec:q-prelim}

We recall the notation used for the $q$-binomial transforms; see
\cite[Section~17.2]{DLMF}. For $m\geq0$, the \emph{$q$-Pochhammer}
symbol is defined by
\[
(z;q)_{m}:=\prod^{m-1}_{\ell=0}(1-zq^{\ell})\quad\text{and}\quad(z;q)_{0}=1.
\]

The \emph{$q$-binomial coefficient}, also called the \emph{Gaussian
polynomial}, is defined by
\[
\qbinom{k}{\ell}:=\begin{cases}
{\displaystyle \frac{(q;q)_{k}}{(q;q)_{\ell}(q;q)_{k-\ell}},} & 0\leq\ell\leq k,\\[6pt]
0, & \text{otherwise.}
\end{cases}
\]
In particular,
\[
\lim_{q\rightarrow1}\qbinom{k}{\ell}=\binom{k}{\ell}.
\]

The \emph{finite $q$-binomial theorem} \cite[Eq.~(17.2.35)]{DLMF}
states that
\[
(-t;q)_{k}=\sum^{k}_{\ell=0}q^{\binom{\ell}{2}}\qbinom{k}{\ell}t^{\ell}.
\]
In this work, we use the following two forms:
\begin{align}
\prod^{k-1}_{r=0}(q^{r}z+x) & =\sum^{k}_{\ell=0}q^{\binom{\ell}{2}}\qbinom{k}{\ell}z^{\ell}x^{k-\ell},\label{eq:qBinomialTheorem}\\
\prod^{k-1}_{r=0}(z+q^{r}x) & =\sum^{k}_{\ell=0}q^{\binom{\ell}{2}}\qbinom{k}{\ell}z^{k-\ell}x^{\ell}.\label{eq:qBinomialReversed}
\end{align}
By replacing $z$ with the umbral symbol $\ua$ and then evaluating,
(\ref{eq:qBinomialTheorem}) gives $\widetilde{a}_{k}(x;q)$ and (\ref{eq:qBinomialReversed})
gives $a_{k}(x;q)$ in (\ref{eq:QTransforms}), respectively. When
$q\rightarrow1$, both transforms reduce to the ordinary binomial
transform (\ref{eq:BinomialTransformak}).

\section{Main results}\label{sec:main}

\subsection{The umbral symbolic expression of Hankel determinants}\label{subsec:umbral}

We first recall the Vandermonde determinant formula 
\begin{equation}
\Delta(z_{0},\ldots,z_{n}):=\det\begin{pmatrix}z^{0}_{0} & z_{0} & \cdots & z^{n}_{0}\\
z^{0}_{1} & z_{1} & \cdots & z^{n}_{1}\\
\vdots & \vdots & \ddots & \vdots\\
z^{0}_{n} & z_{n} & \cdots & z^{n}_{n}
\end{pmatrix}=\prod_{0\leq i<j\leq n}(z_{j}-z_{i}).\label{eq:Vandermonde}
\end{equation}
For convenience, we shall use the two constants (only depending on
$n$): 
\[
N=\binom{n+1}{2}\qquad\text{and}\qquad C=\binom{n+1}{3};
\]
both are used in Thm.~\ref{thm:qKnown}. The following polynomial
form of (\ref{eq:Vandermonde}) can be found at, e.g., \cite[Prop.~1, p.~5]{LaoK}.
\begin{lem}
\label{lem:PolyVandermonde} Let $p_{k}(z)$ be a polynomial of degree
at most $k$, with coefficient $c_{k}$ of $z^{k}$, for $0\leq k\leq n$.
Then, 
\[
\det_{0\leq i,k\leq n}(p_{k}(z_{i}))=\left(\prod^{n}_{k=0}c_{k}\right)\Delta(z_{0},\ldots,z_{n}).
\]
\end{lem}

Now, we are ready to restate and prove (\ref{eq:intro-umbral}). 
\begin{thm}
\label{thm:HankelUmbral} Let $\ua_{0},\ldots,\ua_{n}$ be independent
umbrae for sequence $(a_{k})$. Then
\[
H_{n}(a_{k})=\ev_{a}\!\left[\left(\prod^{n}_{j=0}\ua^{j}_{j}\right)\Delta(\ua_{0},\ldots,\ua_{n})\right].
\]
\end{thm}

\begin{proof}
For each row of the Hankel matrix, we associate an independent umbral
symbol $\ua_{i}$, for $i=0,\ldots,n$. Each summand in the determinant
contains exactly one entry from each row. Thus, by independent evaluation,
\begin{align*}
H_{n}(a_{k}) & =\ev_{a}\!\left[\det\begin{pmatrix}\ua^{0}_{0} & \ua^{1}_{0} & \cdots & \ua^{n}_{0}\\
\ua^{1}_{1} & \ua^{2}_{1} & \cdots & \ua^{n+1}_{1}\\
\vdots & \vdots & \ddots & \vdots\\
\ua^{n}_{n} & \ua^{n+1}_{n} & \cdots & \ua^{2n}_{n}
\end{pmatrix}\right]\\
 & =\ev_{a}\!\left[\left(\prod^{n}_{i=0}\ua^{i}_{i}\right)\det\begin{pmatrix}\ua^{0}_{0} & \ua_{0} & \cdots & \ua^{n}_{0}\\
\ua^{0}_{1} & \ua_{1} & \cdots & \ua^{n}_{1}\\
\vdots & \vdots & \ddots & \vdots\\
\ua^{0}_{n} & \ua_{n} & \cdots & \ua^{n}_{n}
\end{pmatrix}\right].
\end{align*}
The proof is complete by the Vandermonde determinant formula (\ref{eq:Vandermonde}).
\end{proof}

Averaging over the permutations gives Heine’s formula in umbral notation.
We include the argument since we will use the resulting squared Vandermonde
in the Bernoulli case.
\begin{cor}
Let $\ua_{0},\ldots,\ua_{n}$ be independent umbrae for sequence $(a_{k})$.
Then,
\begin{equation}
H_{n}(a_{k})=\frac{1}{(n+1)!}\ev_{a}\left[\left(\Delta(\ua_{0},\ldots,\ua_{n})\right)^{2}\right].\label{eq:AverageHankel}
\end{equation}
\end{cor}

\begin{proof}
We average over the permutations of the independent copies $\ua_{0},\ldots,\ua_{n}$. 
\begin{enumerate}
\item Since all umbral symbols are independent, any permutation $\sigma\in S_{n+1}$
preserves the value of the expression. Thus
\[
H_{n}(a_{k})=\ev_{a}\!\left[\left(\prod^{n}_{j=0}\ua^{j}_{\sigma(j)}\right)\Delta(\ua_{\sigma(0)},\ldots,\ua_{\sigma(n)})\right].
\]
\item On the other hand, 
\[
\Delta(\ua_{\sigma(0)},\ldots,\ua_{\sigma(n)})=\mathrm{sgn}(\sigma)\Delta(\ua_{0},\ldots,\ua_{n}),
\]
by interchanging rows and the Leibniz expansion of determinants. 
\end{enumerate}
Thus, noting $\left|S_{n+1}\right|=(n+1)!$, we have 
\begin{align*}
H_{n}(a_{k}) & =\frac{1}{(n+1)!}\sum_{\sigma\in S_{n+1}}\ev_{a}\!\left[\left(\prod^{n}_{j=0}\ua^{j}_{\sigma(j)}\right)\Delta(\ua_{\sigma(0)},\ldots,\ua_{\sigma(n)})\right]\\
 & =\frac{1}{(n+1)!}\ev_{a}\left[\Delta(\ua_{0},\ldots,\ua_{n})\sum_{\sigma\in S_{n+1}}\mathrm{sgn}(\sigma)\prod^{n}_{j=0}\ua^{j}_{\sigma(j)}\right].
\end{align*}
It is easy to see that for the Vandermonde matrix 
\[
(\alpha_{ij})_{(n+1)\times(n+1)}=\begin{pmatrix}\ua^{0}_{0} & \ua_{0} & \cdots & \ua^{n}_{0}\\
\ua^{0}_{1} & \ua_{1} & \cdots & \ua^{n}_{1}\\
\vdots & \vdots & \ddots & \vdots\\
\ua^{0}_{n} & \ua_{n} & \cdots & \ua^{n}_{n}
\end{pmatrix},
\]
the entries are $\alpha_{ij}=\ua^{j-1}_{i-1}$; and the Leibniz expansion
shows 
\[
\Delta(\ua_{0},\ldots,\ua_{n})=\sum_{\sigma\in S_{n+1}}\mathrm{sgn}(\sigma)\prod^{n}_{j=0}\ua^{j}_{\sigma(j)},
\]
and the proof is complete. 
\end{proof}

\begin{rem}
The passage from the single Vandermonde to its square also appears
in Zeilberger \cite{Zeilberger} and in the proof of Krattenthaler
\cite[Sect.~6, Lem.~8]{KrattenthalerII}. In our indexing the determinant
has $n+1$ rows, which gives the factor $1/(n+1)!$. Luque and Thibon
\cite[Sect.~2, Eq.~(7)]{LuqueThibon} give the squared formula for
a general sequence as the case $k=1$ of a hyperdeterminant identity.
\end{rem}

\begin{example}
\label{ex:SmallOrders} To apply (\ref{eq:intro-umbral}) or (\ref{eq:AverageHankel}),
we need to expand the symbolic expression into monomials and then
apply the umbral evaluation; these symbolic expressions only match
the calculation via evaluation, and not all satisfy algebraic relations
are satisfied. For example
\[
\ev_{a}\left[\ua_{1}-\ua_{2}\right]=a_{1}a_{0}-a_{1}a_{0}=0
\]
does NOT imply
\[
\ev_{a}\left[(\ua_{1}-\ua_{2})^{2}\right]=0.
\]
Compare it with the calculation of $H_{1}(a_{k})$ below. 
\begin{itemize}
\item For the simplest case $n=0$, we should apply that the zeroth powers
provide the factors $a_{0}$, which is necessary. This convention
gives 
\[
H_{0}(a_{k})=\ev_{a}[\ua^{0}_{0}]=a_{0}.
\]
\item For $n=1$, we have 
\begin{align*}
H_{1}(a_{k}) & =\ev_{a}[\ua^{0}_{0}\ua_{1}(\ua_{1}-\ua_{0})]\\
 & =\ev_{a}[\ua^{0}_{0}\ua^{2}_{1}-\ua_{0}\ua_{1}]=a_{0}a_{2}-a^{2}_{1}=\det\begin{pmatrix}a_{0} & a_{1}\\
a_{1} & a_{2}
\end{pmatrix}.
\end{align*}
Or, alternatively 
\begin{align*}
H_{1}(a_{k}) & =\frac{1}{2}\ev_{a}\left[\left(\ua_{1}-\ua_{0}\right)^{2}\right]=\frac{\ev_{a}[\ua^{2}_{1}+\ua^{2}_{0}-2\ua_{1}\ua_{0}]}{2}\\
 & =\frac{\ev_{a}[\ua^{2}_{1}\ua^{0}_{0}+\ua^{2}_{0}\ua^{0}_{1}-2\ua_{1}\ua_{0}]}{2}=a_{0}a_{2}-a^{2}_{1}.
\end{align*}
\item For $n=2$, (\ref{eq:intro-umbral}) becomes
\[
\ua^{0}_{0}\ua_{1}\ua^{2}_{2}(\ua_{2}-\ua_{1})(\ua_{2}-\ua_{0})(\ua_{1}-\ua_{0}).
\]
Expanding it gives 
\begin{align*}
H_{2}(a_{k}) & =\ev_{a}\bigl[\ua^{0}_{0}\ua^{2}_{1}\ua^{4}_{2}-\ua_{0}\ua_{1}\ua^{4}_{2}-\ua^{0}_{0}\ua^{3}_{1}\ua^{3}_{2}\\
 & \hspace{4.6em}{}+\ua^{2}_{0}\ua_{1}\ua^{3}_{2}+\ua_{0}\ua^{3}_{1}\ua^{2}_{2}-\ua^{2}_{0}\ua^{2}_{1}\ua^{2}_{2}\bigr]\\
 & =a_{0}a_{2}a_{4}-a^{2}_{1}a_{4}-a_{0}a^{2}_{3}+2a_{1}a_{2}a_{3}-a^{3}_{2}\\
 & =\det\begin{pmatrix}a_{0} & a_{1} & a_{2}\\
a_{1} & a_{2} & a_{3}\\
a_{2} & a_{3} & a_{4}
\end{pmatrix}.
\end{align*}
\end{itemize}
\end{example}

We now apply Zeilberger’s common-shift argument to Thm.~\ref{thm:InvariantBinomial}. 
\begin{proof}[Symbolic proof of Thm.~\ref{thm:InvariantBinomial}]
By the binomial theorem and the symbolic evaluation, we have 
\[
a_{k}(x)=\sum^{k}_{\ell=0}\binom{k}{\ell}a_{\ell}x^{k-\ell}=\ev_{a}[(\ua+x)^{k}].
\]
Following the proof of (\ref{eq:intro-umbral}), we replace each $\ua_{j}$
by $\ua_{j}+x$. Since $x$ cancels in the differences, we obtain
\begin{align*}
H_{n}(a_{k}(x)) & =\frac{1}{(n+1)!}\ev_{a}\left[\left(\Delta(\ua_{0}+x,\ldots,\ua_{n}+x)\right)^{2}\right]\\
 & =\frac{1}{(n+1)!}\ev_{a}\left[\prod_{0\leq i<j\leq n}\left((\ua_{j}+x)-(\ua_{i}+x)\right)^{2}\right]\\
 & =\frac{1}{(n+1)!}\ev_{a}\left[\prod_{0\leq i<j\leq n}\left(\ua_{j}-\ua_{i}\right)^{2}\right]=H_{n}(a_{k}).\qedhere
\end{align*}
\end{proof}

\subsection{The half-degree phenomenon for even-indexed Bernoulli polynomials
}\label{subsec:bernoulli-degree}

In this subsection, we consider 
\[
D(x;n):=H_{n}\left(B_{2k}\left(\frac{x+1}{2}\right)\right),
\]
which is a polynomial in $x$ of degree $2N=n(n+1)$, as proven in
\cite[Thm.~1.2 and Rem.~1.3]{AAM}. Since
\[
B_{2k}\left(\frac{x+1}{2}\right)=\ev_{B}\text{\ensuremath{\left[\left(\ub+\frac{x+1}{2}\right)^{2k}\right]}= }\ev_{B'}\left[\left(\ub'+\frac{x}{2}\right)^{2k}\right],
\]
where $\ub'=\ub+1/2$, as stated in Subsection \ref{subsec:bernoulli-prelim},
by the same discussion in the proof of (\ref{eq:AverageHankel}),
we have the following symbolic expression. 
\begin{prop}
\[
D(x;n)=\frac{1}{(n+1)!}\ev_{B'}\left[\left(\prod_{0\leq i<j\leq n}\left(x+\ub'_{i}+\ub'_{j}\right)(\ub'_{j}-\ub'_{i})\right)^{2}\right].
\]
\end{prop}

\begin{proof}
Letting $\ua_{j}=(\ub'_{j}+x/2)^{2}$ in (\ref{eq:AverageHankel})
to see 
\begin{align*}
H_{n}\left(B_{2k}\left(\frac{1+x}{2}\right)\right) & =\frac{1}{(n+1)!}\ev_{B'}\left[\left(\Delta\left(\left(\ub'_{0}+\frac{x}{2}\right)^{2},\ldots,\left(\ub'_{n}+\frac{x}{2}\right)^{2}\right)\right)^{2}\right]\\
 & =\frac{1}{(n+1)!}\ev_{B'}\left[\left(\prod_{0\leq i<j\leq n}\left(\left(\ub'_{j}+\frac{x}{2}\right)^{2}-\left(\ub'_{i}+\frac{x}{2}\right)^{2}\right)\right)^{2}\right]\\
 & =\frac{1}{(n+1)!}\ev_{B'}\left[\left(\prod_{0\leq i<j\leq n}\left(x+\ub'_{i}+\ub'_{j}\right)(\ub'_{j}-\ub'_{i})\right)^{2}\right].\qedhere
\end{align*}
\end{proof}

\begin{cor}
The polynomial $D(x;n)$ has degree in $x$, at most $2N=n(n+1)$.
And the (leading) coefficient of $x^{2N}$ in $D(x;n)$ is 
\[
H_{n}\left(B_{k}\left(\frac{1}{2}\right)\right)=\frac{1}{(n+1)!}\ev_{B'}\left[\left(\Delta(\ub'_{0},\ldots,\ub'_{n})\right)^{2}\right].
\]
\end{cor}

\begin{proof}
The highest possible degree in $x$ of $D(x;n)$ is 
\[
2\sum_{0\leq i<j\leq n}1=n(n+1)=2N.
\]
The coefficient of $x^{2N}$ is 
\[
\frac{1}{(n+1)!}\ev_{B'}\left[\prod_{0\leq i<j\leq n}(\ub'_{j}-\ub'_{i})^{2}\right]=\frac{1}{(n+1)!}\ev_{B'}\left[\left(\Delta(\ub'_{0},\ldots,\ub'_{n})\right)^{2}\right],
\]
which is $H_{n}(B_{k}(1/2))$, by letting $\ua=\ub'=\ub+1/2$ in (\ref{eq:AverageHankel}).
The product evaluation in \cite[Thm.~1.2]{AAM} shows that this coefficient
is nonzero.
\end{proof}

\begin{rem}
In fact, one can apply (\ref{eq:intro-umbral}) to have 
\[
H_{n}\left(B_{2k}\left(\frac{1+x}{2}\right)\right)=\underset{\text{Product }I}{\underbrace{\left(\prod^{n}_{j=0}\left(\ub'_{j}+\frac{x}{2}\right)^{2j}\right)}}\underset{\text{Product }II}{\underbrace{\prod_{0\leq i<j\leq n}\left(\left(\ub'_{j}+\frac{x}{2}\right)^{2}-\left(\ub'_{i}+\frac{x}{2}\right)^{2}\right)}}.
\]
If we do not cancel the $x^{2}$ term in the count, the highest possible
degree is
\[
\underset{\text{From Product }I}{\underbrace{\left(\sum^{n}_{j=1}2j\right)}}+\underset{\text{From Product }II}{\underbrace{\left(\sum_{0\leq i<j\leq n}2\right)}}=4N,
\]
which is the degree of each term in the Leibniz expansion of the determinant.
(See \cite[Rem.~1.3]{AAM}.) In each factor of Product II, the two
terms $x^{2}/4$ cancel. The difference of squares is $(\ub'_{j}-\ub'_{i})(x+\ub'_{i}+\ub'_{j})$,
so Product II has degree $N$ in $x$. Product I has degree $2N$.
Thus the expression with one Vandermonde has degree $3N$ before umbral
evaluation. In the squared expression, $x$ occurs only in the $N$
factors $(x+\ub'_{i}+\ub'_{j})^{2}$, which gives the bound $2N$
directly.
\end{rem}

\subsection{The $q$-binomial transforms }\label{subsec:q-transforms}

We now consider the two $q$-transforms in (\ref{eq:QTransforms}),
also studied in \cite{AAM}. We continue to use the sequence $\mathbf{a}=(a_{k})_{k\geq0}$
and its independent symbols $\ua_{0},\ldots,\ua_{n}$. 

Let $F_{0}(z;x,q)=1$ and 
\[
F_{k}(z;x,q):=\prod^{k-1}_{\ell=0}(q^{\ell}z+x).
\]
(\ref{eq:qBinomialTheorem}) indicates 
\[
\widetilde{a}_{k}(x;q)=\ev_{a}[F_{k}(\ua;x,q)].
\]
And the leading term of $F_{k}(z;x,q)$, as a polynomial in $z$,
is $q^{\binom{k}{2}}z^{k}$. By Lem.~\ref{lem:PolyVandermonde},
\begin{equation}
\det_{0\leq i,k\leq n}(F_{k}(z_{i};x,q))=q^{\sum^{n}_{k=0}\binom{k}{2}}\Delta(z_{0},\ldots,z_{n})=q^{C}\Delta(z_{0},\ldots,z_{n}).\label{eq:qPolyVandermonde}
\end{equation}

\begin{thm}
\label{thm:qUmbral} For $\widetilde{a}_{k}(x;q)$ in (\ref{eq:QTransforms}),
\begin{equation}
H_{n}(\widetilde{a}_{k}(x;q))=q^{C}\ev_{a}\!\left[\left(\prod^{n}_{i=0}\prod^{i-1}_{\ell=0}(q^{\ell}\ua_{i}+x)\right)\prod_{0\leq i<j\leq n}(q^{j}\ua_{j}-q^{i}\ua_{i})\right].\label{eq:qUmbral}
\end{equation}
\end{thm}

\begin{proof}
Since 
\[
F_{i+j}(z;x,q)=F_{i}(z;x,q)F_{j}(q^{i}z;x,q),
\]
we associate $\ua_{i}$ with row $i$ of the Hankel matrix. Before
evaluation, factor $F_{i}(\ua_{i};x,q)$ from that row to obtain 
\[
\det_{0\leq i,j\leq n}(F_{i+j}(\ua_{i};x,q))=\left(\prod^{n}_{i=0}F_{i}(\ua_{i};x,q)\right)\det_{0\leq i,j\leq n}(F_{j}(q^{i}\ua_{i};x,q)).
\]
Put $z_{i}=q^{i}\ua_{i}$ in (\ref{eq:qPolyVandermonde}). The second
determinant is 
\[
q^{C}\prod_{0\leq i<j\leq n}(q^{j}\ua_{j}-q^{i}\ua_{i}).
\]
Applying independent evaluation proves (\ref{eq:qUmbral}). 
\end{proof}

To re-prove part b) of Thm.~\ref{thm:qKnown}, we recall the Vandermonde
product
\begin{equation}
\prod_{0\leq i<j\leq n}(q^{j}-q^{i})=(-1)^{N}q^{C}\prod^{n}_{j=1}(1-q^{j})^{n+1-j}.\label{eq:qVandermonde}
\end{equation}
which was also used in \cite[p.~13]{AAM}.
\begin{cor}
\label{cor:qHalfDegree} For every $n\geq0$, the determinant $H_{n}(\widetilde{a}_{k}(x;q))$
has degree at most $N=n(n+1)/2$, and 
\[
[x^{N}]H_{n}(\widetilde{a}_{k}(x;q))=(-1)^{N}q^{2C}\left(\prod^{n}_{k=0}a_{k}\right)\prod^{n}_{j=1}(1-q^{j})^{n+1-j}.
\]
Its degree is exactly $N$ when this coefficient is nonzero. 
\end{cor}

\begin{proof}
The nested product 
\[
\prod^{n}_{i=0}\prod^{i-1}_{\ell=0}(q^{\ell}\ua_{i}+x)
\]
in (\ref{eq:qUmbral}) is monic in $x$, with degree 
\[
\sum^{n}_{i=1}\sum^{i-1}_{\ell=0}1=\sum^{n}_{i=1}i=N.
\]
The coefficient of $x^{N}$ in the evaluated expression is therefore
\begin{align*}
[x^{N}]H_{n}(\widetilde{a}_{k}(x;q)) & =q^{C}\ev_{a}\!\left[\prod_{0\leq i<j\leq n}(q^{j}\ua_{j}-q^{i}\ua_{i})\right]=q^{C}\det_{0\leq i,j\leq n}(q^{ij}a_{j})\\
 & =q^{C}\left(\prod^{n}_{j=0}a_{j}\right)\det_{0\leq i,j\leq n}(q^{ij})=q^{C}\left(\prod^{n}_{j=0}a_{j}\right)\prod_{0\leq i<j\leq n}(q^{j}-q^{i}).
\end{align*}
The proof is complete by (\ref{eq:qVandermonde}). 
\end{proof}

\begin{rem}
For comparison, the other transform in (\ref{eq:QTransforms}) has
the one-symbol expression 
\[
a_{k}(x;q)=\ev_{a}\!\left[\prod^{k-1}_{\ell=0}(\ua+q^{\ell}x)\right].
\]
Then, applying the row factorization leads to

\[
H_{n}(a_{k}(x;q))=\ev_{a}\left[\left(\prod^{n}_{i=1}\prod^{i-1}_{\ell=0}(\mathcal{A}_{i}+q^{\ell}x)\right)\det_{0\le i,j\le n}\left(\prod^{j-1}_{\ell=0}(\mathcal{A}_{i}+q^{i+\ell}x)\right)\right].
\]
Here the factors in column $j$ still contain $q^{i+\ell}x$, which
depends on the row $i$. Thus the polynomial-basis Vandermonde argument
used for $\widetilde{a}_{k}(x;q)$ does not apply to this determinant.
\end{rem}


\begin{thebibliography}{10}
\bibitem{DLMF} G. E. Andrews, \emph{$q$-Hypergeometric and related
functions}, in: NIST Handbook of Mathematical Functions, U.S. Dept.,
Commerce, Washington, DC, 2010, pp.~419--433.

\bibitem{AAM} S. Chern, L. Jiu, S. Li, and L. Wang, Leading coefficient
in the Hankel determinants related to binomial and $q$-binomial transforms,
\emph{Adv. Appl. Math}. \textbf{176} (2026), Article 103051.

\bibitem{RightShifts}K. Dilcher and L. Jiu, Hankel determinants of
shifted sequences of Bernoulli and Euler numbers, \emph{Contrib. Discrete
Math}.\textbf{ 18} (2023), 146--175.

\bibitem{ZagierI}A.~Dixit, V.~H.~Moll, and C.~Vignat, The Zagier
modification of Bernoulli numbers and a polynomial extension. Part
I, \emph{Ramanujan J}., \textbf{33} (2014), 379--422.

\bibitem{JiuLi} L. Jiu and Y. Li Hankel determinants of certain sequences
of Bernoulli polynomials. A direct proof of an inverse matrix entry
from Statistics, \emph{Contrib. Discrete Math}.\textbf{ 19} (2024),
64--84.

\bibitem{JiuMollVignatBarnes}L. Jiu, V. H. Moll, and C. Vignat, A
symbolic approach to some identities for Bernoulli-Barnes polynomials,
\emph{Int. J. Number Theory} \textbf{12} (2016), 649--662.

\bibitem{JiuShi} L. Jiu and D. Y. H. Shi, Orthogonal polynomials
and connection to generalized Motzkin numbers for higher-order Euler
polynomials, \emph{J. Number Theory} \textbf{199} (2019), 389--402.

\bibitem{LaoK} C. Krattenthaler, Advanced Determinant Calculus, \emph{S\'{e}minaire
Lotharingien de Combinatoire} \textbf{42} (1999), Article B42q.

\bibitem{KrattenthalerII}C. Krattenthaler, Hankel determinants of
linear combinations of moments of orthogonal polynomials, II, \emph{Ramanujan
J.} \textbf{61} (2023), 597--627.

\bibitem{LuqueThibon}J.-G. Luque and J.-Y. Thibon, Hankel hyperdeterminants
and Selberg integrals, \emph{J. Phys. A: Math. Gen.} \textbf{36} (2003),
5267--5292.

\bibitem{MuWangYeh}L. Mu, Y. Wang, and Y. Yeh, Hankel determinants
of linear combinations of consecutive Catalan-like numbers, \emph{Discrete
Math}. \textbf{340} (2017), 3097--3103.

\bibitem{Muir} T. Muir and W. H. Metzler, \emph{A Treatise on the
Theory of Determinants}, Dover Publications, Inc., New York, NY, 1960.

\bibitem{Zeilberger}D. Zeilberger, An umbral approach to the Hankel
transform for sequences, \emph{The Personal Journal of Shalosh B.
Ekhad and Doron Zeilberger}, November 8, 2005.

\end{thebibliography}
\end{document}